\documentclass[11pt,a4paper]{article}
\usepackage[margin=27mm]{geometry}
\usepackage[T1]{fontenc}
\usepackage{lmodern,amsmath,amssymb,amsthm,mathtools,booktabs,microtype}
\usepackage{tikz}
\usetikzlibrary{decorations.pathreplacing,calc,arrows.meta}
\usepackage{enumitem}
\usepackage{float,needspace}
\usepackage{authblk}
\usepackage[colorlinks=true,linkcolor=blue!50!black,citecolor=blue!50!black,urlcolor=blue!50!black]{hyperref}

\newtheorem{theorem}{Theorem}
\newtheorem{lemma}{Lemma}

\newtheorem{corollary}{Corollary}
\theoremstyle{definition}
\newtheorem{definition}{Definition}
\newtheorem{example}{Example}
\newtheorem{problem}{Problem}
\theoremstyle{remark}
\newtheorem{remark}{Remark}

\newcommand{\rk}{\operatorname{rank}}
\newcommand{\nul}{\operatorname{null}}
\newcommand{\spec}{\operatorname{spec}}

\newcommand{\Q}{\mathbb{Q}}
\newcommand{\Z}{\mathbb{Z}}
\newcommand{\R}{\mathbb{R}}
\newcommand{\ind}[1]{[\,#1\,]}

\tikzset{pv/.style={circle,fill=black,inner sep=1.5pt},
         qv/.style={circle,draw=black,fill=white,inner sep=1.5pt},
         bv/.style={circle,fill=red!75!black,inner sep=1.6pt},
         vv/.style={circle,draw=gray,dashed,fill=white,inner sep=1.5pt}}

\title{\bf Characterization of trees with Laplacian eigenvalues of 
multiplicity $n-d-2$}

\author[ ]{Monther R. Alfuraidan}
\author[ ]{Suliman Khan\thanks{Corresponding author.}}

\affil[ ]{Mathematics Department, College of Computing and Mathematics,\protect\\
King Fahd University of Petroleum \& Minerals, Dhahran, Saudi Arabia\vspace{6pt}}

\affil[ ]{The Interdisciplinary Research Center for Smart Mobility \& Logistics,\protect\\
King Fahd University of Petroleum \& Minerals, Dhahran, Saudi Arabia\vspace{6pt}}

\affil[ ]{Emails: monther@kfupm.edu.sa,~ suliman.khan.1@kfupm.edu.sa}
\date{}

\begin{document}
\maketitle
\begin{abstract}
It is well known that every Laplacian eigenvalue of a tree with $n$ vertices and diameter $d$ has multiplicity at most $n-d$, and the trees attaining $n-d$ or $n-d-1$ have been determined. In this paper, we characterize all trees admitting a Laplacian eigenvalue of multiplicity $n-d-2$. Our main tool is an exact branch deficiency formula, which splits $n-d-m_T(\lambda)$ into three nonnegative terms: branch ranks, adjacent active attachment vertices, and nonsingular interval matrices along a diametral path. When $n-d-2\ge2$, this yields five explicit families, described by congruences modulo $3$, $5$ and $7$, and shows that the eigenvalue belongs to a fixed set of six numbers. In addition, we give a unified proof of the known characterizations for multiplicities $n-d$ and $n-d-1$.
\end{abstract}




\section{Introduction}

Let $T$ be a tree with $n$ vertices and diameter $d$, and let $L_T$ be its Laplacian matrix. For a real number $\lambda$ we write $m_T(\lambda)$ for the multiplicity of $\lambda$ as an eigenvalue of $L_T$, with $m_T(\lambda)=0$ if $\lambda$ is not an eigenvalue. Every symmetric matrix whose graph is $T$ has at least $d+1$ distinct eigenvalues \cite{DJ02}. Hence
\[
m_T(\lambda)\le n-d\qquad\text{for every }\lambda .
\]
It is therefore natural to measure a multiplicity by its distance from this bound. We call
\[
k_T(\lambda):=n-d-m_T(\lambda)\ \ge0
\]
the \emph{diameter deficiency} of $\lambda$,
or simply its \emph{deficiency}.

Let $p(T)$ denote the number of pendant vertices.
Gupta, Lather and Balaji \cite{GLB26} and Wong, Zhen and Xu \cite{WZX26} characterized the trees admitting a Laplacian eigenvalue of multiplicity $p(T)-1$; a closely related characterization for line graphs of trees was given earlier by Yang and Wang \cite{YW23}. Gupta \cite{Gup26} characterized the trees satisfying $m_T(1)=p(T)-2$.
In terms of the diameter, Xue, Liu, Yu and Shu \cite{XLYS20} characterized the trees with a Laplacian eigenvalue of multiplicity $n-d$, in connection with the domination number, and Balaji, Lather and Gupta \cite{BLG27} characterized the trees admitting a Laplacian eigenvalue of multiplicity $n-d$ or $n-d-1$, using the Parter--Wiener theorem \cite{JDS03}.
For general connected graphs, Gupta and Balaji \cite{GB26} characterized the extremal case $m_G(\lambda)=n-d$.

In this paper, we consider the next case and give a complete characterization of the trees admitting a Laplacian eigenvalue of multiplicity $n-d-2$. Our approach separates the eigenvalue equations on a diametral path from those on its branches. For a fixed diametral path $P$, our main tool, Theorem~\ref{thm:branch}, gives
\begin{equation}\label{eq:intro}
n-d-m_T(\lambda)=\sum_C\rk B_C(\lambda)+c(\lambda)+\nu(\lambda),
\end{equation}
where $B_C(\lambda)=L_T[V(C)]-\lambda I$ is the shifted grounded Laplacian of a branch,
$c(\lambda)$ counts adjacent active attachment indices, and $\nu(\lambda)$ counts nonsingular interval matrices.
Precise definitions are given in Section~\ref{sec:branch}.
Each term has a direct meaning.
Since $\rk B_C(\lambda)=|V(C)|-\nul B_C(\lambda)$, the first term counts the vertices off $P$ that do not contribute a free parameter to the eigenspace.
An active branch forces every eigenvector to vanish at its attachment vertex and thus cuts $P$ there; $c(\lambda)$ counts pairs of cuts at adjacent vertices, between which no interval remains.
On each remaining interval of $P$ the eigenvalue equations form a tridiagonal system, and $\nu(\lambda)$ counts the intervals on which this system has only the zero solution.
All three terms are nonnegative integers, so the deficiency acts as a budget that they must share.
For deficiency $0$ and multiplicity at least two (that is, when $T$ is not a path), every term vanishes; this forces a caterpillar with $\lambda=1$.
For deficiency $1$, assuming that the eigenvalue has multiplicity at least two, the single unit comes either from one bad gap of a caterpillar, contributing through $c(\lambda)$ or $\nu(\lambda)$, or from one branch of rank one, which must be a pendant path of length two.
For deficiency $2$, the two units can be distributed in only a few ways.
Together with an arithmetic restriction on nonintegral eigenvalues (Lemma~\ref{lem:arith}), this leads to the five families $\Theta_1,\dots,\Theta_5$ below, described by congruences modulo $3$, $5$ and $7$.
As consequences, we show that only six eigenvalues can have multiplicity $n-d-2\ge2$, and we obtain a unified proof of the known characterizations for multiplicities $n-d$ and $n-d-1$.

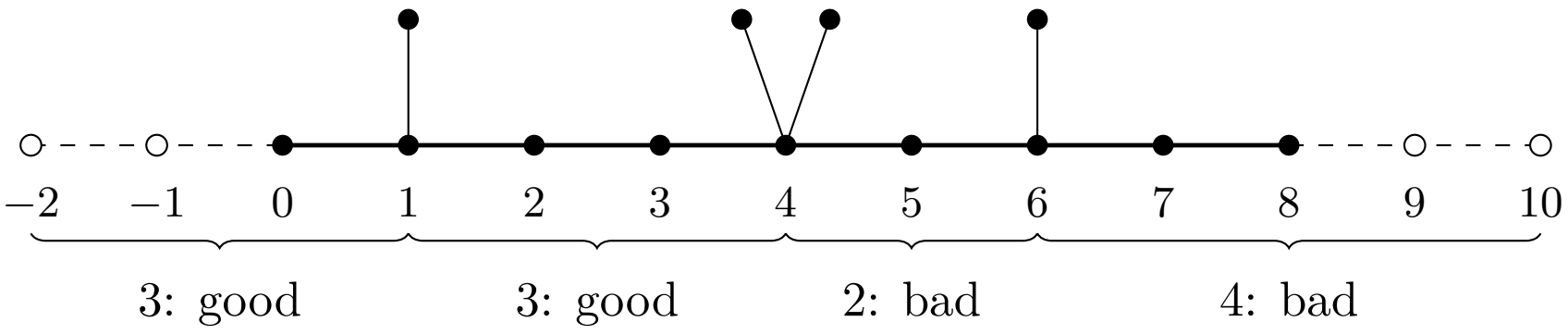
\begin{figure}[H]
\centering
\begin{tikzpicture}[
  x=0.9cm,
  y=0.9cm,
  every node/.style={font=\small},
  realvertex/.style={
    circle,fill=black,inner sep=1.5pt
  },
  auxiliaryvertex/.style={
    circle,draw=black,fill=white,inner sep=1.5pt
  }
]

\draw[line width=0.9pt] (0,0)--(8,0);
\draw[dashed] (-2,0)--(0,0);
\draw[dashed] (8,0)--(10,0);

\draw
  (1,0)--(1,1)
  (4,0)--(3.65,1)
  (4,0)--(4.35,1)
  (6,0)--(6,1);

\foreach \i in {0,...,8}
  \node[realvertex] at (\i,0) {};

\foreach \x/\y in {1/1,3.65/1,4.35/1,6/1}
  \node[realvertex] at (\x,\y) {};

\foreach \i in {-2,-1,9,10}
  \node[auxiliaryvertex] at (\i,0) {};

\foreach \i in {-2,-1,...,10}
  \node[below=5pt,font=\footnotesize]
    at (\i,0) {$\i$};

\draw[decorate,decoration={brace,mirror,amplitude=3pt}]
  (-2,-0.7)--(1,-0.7)
  node[midway,below=6pt] {$3$: good};

\draw[decorate,decoration={brace,mirror,amplitude=3pt}]
  (1,-0.7)--(4,-0.7)
  node[midway,below=6pt] {$3$: good};

\draw[decorate,decoration={brace,mirror,amplitude=3pt}]
  (4,-0.7)--(6,-0.7)
  node[midway,below=6pt] {$2$: bad};

\draw[decorate,decoration={brace,mirror,amplitude=3pt}]
  (6,-0.7)--(10,-0.7)
  node[midway,below=6pt] {$4$: bad};

\end{tikzpicture}
\caption{The gap conditions for a caterpillar with
$n=13$, $d=8$, and $J=\{1,4,6\}$.
Filled vertices and solid edges belong to $T$;
open vertices and dashed edges indicate virtual
extensions.
Here $J^*=\{-2,1,4,6,10\}$.
Exactly two consecutive gaps are bad, so
$T\in\Theta_1$ and $m_T(1)=3$
by Corollary~\ref{cor:cat}.}
\label{fig:virtual}
\end{figure}

To state the main classification, fix a diametral path $P=v_0\cdots v_d$ and let

\[
J=\{\,i:\ v_i\text{ has a pendant neighbour outside }P\,\},\qquad J^*=J\cup\{-2,\,d+2\}.
\]
Thus $J^*$ is $J$ together with two \emph{virtual indices}, two steps beyond the ends of $P$ (Figure~\ref{fig:virtual}). List $J^*=\{j_0<j_1<\cdots<j_{r+1}\}$. A \emph{gap} is a pair $(j_s,j_{s+1})$ of consecutive elements. The gap is \emph{good} if $j_{s+1}-j_s\equiv0\pmod3$, and \emph{bad} otherwise. Let $\beta(T)$ be the number of bad gaps; dependence on the fixed path is suppressed in the notation.

For example, a caterpillar has $m_T(1)=n-d$ iff all gaps are good (Corollary~\ref{cor:cat}); this recovers the condition on pendant distances in \cite{BLG27}.

\begin{definition}\label{def:classes}
Let $T$ be a tree with a diametral path $P=v_0\cdots v_d$. Call a vertex outside $P$ \emph{internal} if it is not pendant. Every attachment index below lies in $\{1,\ldots,d-1\}$, and all leg lengths are positive integers.
\begin{enumerate}[label=$(\Theta_{\arabic*})$,leftmargin=3.2em]
\item $T$ is a caterpillar (no internal vertex outside $P$) and $\beta(T)=2$.
\item Every component of $T-V(P)$ is a single vertex,
except one component $C$ that is a star $K_{1,t}$,
$t\ge1$, rooted at its centre $w$ and attached
to $v_i$.
The following conditions hold:
\begin{enumerate}[label=(\alph*)]
\item if $i\in J$, every gap of $J^*$ is good;
\item if $i\notin J$, let $(a,b)$ be the unique
gap with $a<i<b$.
Every other gap is good, and
\[
(i-a,b-i)\equiv(0,0)\ \text{or}\ (2,2)\pmod3.
\]
\end{enumerate}
\item $T$ is a spider $S(3,\ell_1,\ell_2)$ with legs of lengths $3$, $\ell_1$ and $\ell_2$, where $\ell_1\equiv\ell_2\equiv3\pmod7$.
\item $T$ is obtained from $P$ by attaching a pendant path of length two at $v_i$ and another at $v_j$, where $i\le j$ and
\[
i\equiv2,\qquad d-j\equiv2,\qquad j-i\equiv0\pmod5 .
\]
\Needspace{9\baselineskip}
\item $T$ is obtained from $P$ by attaching a pendant path of length two at $v_i$ and a pendant vertex at $v_j$, where either
 \begin{enumerate}[label=(\alph*)]
 \item $j=i$ and $i\equiv d-i\equiv2\pmod 5$; or
 \item $j<i$, $d-i\equiv2\pmod5$ and $(i,j)\equiv(1,0),\,(1,3)$ or $(2,2)\pmod5$; or
 \item $j>i$, $i\equiv2\pmod5$ and $(d-i,\,d-j)\equiv(1,0),\,(1,3)$ or $(2,2)\pmod5$.
 \end{enumerate}
\end{enumerate}
\end{definition}

We now state our main result, which gives a complete
characterization of trees admitting a Laplacian
eigenvalue of multiplicity $n-d-2$.

\begin{theorem}\label{thm:main}
Let $T$ be a tree with $n$ vertices and diameter $d$, where $n\ge d+3$, and let $P$ be any diametral path of $T$. Then $L_T$ has an eigenvalue of multiplicity $n-d-2$ if and only if $n=d+3$ or $T\in\Theta_1\cup\Theta_2\cup\Theta_3\cup\Theta_4\cup\Theta_5$. More precisely:
\begin{enumerate}[label=\textup{(\roman*)}]
\item if $n=d+3$, then $m_T(0)=1=n-d-2$;
\item if $T\in\Theta_1\cup\Theta_2$, then $m_T(1)=n-d-2$;
\item if $T\in\Theta_3$, then $n=d+4$, and each root of $t^3-5t^2+6t-1$, namely $2-2\cos\frac{\pi}{7}$, $2-2\cos\frac{3\pi}{7}$, $2-2\cos\frac{5\pi}{7}$, has multiplicity $2=n-d-2$;
\item if $T\in\Theta_4$, then $n=d+5$, and $\frac{3\pm\sqrt5}{2}$ have multiplicity $3=n-d-2$;
\item if $T\in\Theta_5$, then $n=d+4$, and $\frac{3\pm\sqrt5}{2}$ have multiplicity $2=n-d-2$.
\end{enumerate}
Conversely, if $m_T(\lambda)=n-d-2\ge2$, then $T$ and $\lambda$ are as in \textup{(ii)}--\textup{(v)}.
\end{theorem}

In particular, for multiplicity $n-d-2\ge2$ only six eigenvalues can occur, independently of the order and diameter of the tree (Corollary~\ref{cor:spectral}).

Some of these families are related to earlier results involving the number $p(T)$ of pendant vertices.
In $\Theta_1$ we have $m_T(1)=p(T)-3$, and in $\Theta_2$ we have $m_T(1)=p(T)-2$; thus $\Theta_2$ lies in the class of trees characterized by Gupta \cite{Gup26}.
The nonintegral eigenvalues in $\Theta_3$ and $\Theta_4$ have multiplicity $p(T)-1$, so the sufficiency of these two families also follows from \cite{GLB26}.
Related descriptions of Laplacian eigenvalue multiplicities in starlike trees, using grounded path spectra and branch-length conditions, are given in \cite{Par25}.
Although some of the families in Theorem~\ref{thm:main} are connected with these existing characterizations, our principal contributions are the following: the exact branch deficiency formula (Theorem~\ref{thm:branch}), the complete diameter-based classification of trees with a Laplacian eigenvalue of multiplicity $n-d-2$ (Theorem~\ref{thm:main}), and a unified framework that treats the deficiencies $0$, $1$ and $2$ by the same argument.

The paper is organized as follows.
Section~\ref{sec:prelim} collects notation and auxiliary facts.
Section~\ref{sec:branch} proves the branch deficiency formula and the key lemmas.
Section~\ref{sec:proof} proves Theorem~\ref{thm:main}.
Section~\ref{sec:results} proves Corollary~\ref{cor:spectral}, gives examples, and gives a unified proof of the cases $n-d$ and $n-d-1$.
Section~\ref{sec:open} discusses larger deficiencies and graphs with cycles. The following diagram shows how the main results depend on each other; an arrow from one result to another means that the first is used in the proof of the second.

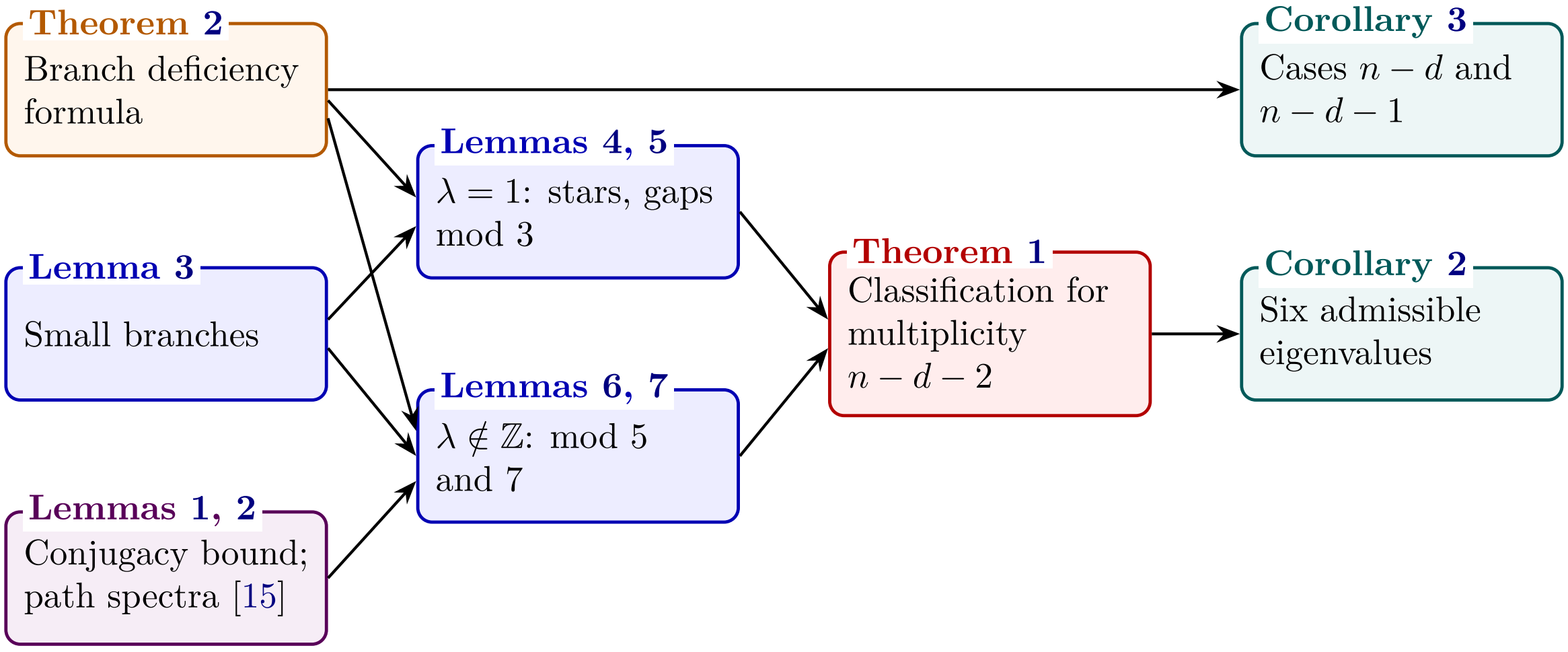
\begin{center}
\begin{tikzpicture}[
  font=\small,
  rbox/.style={draw=#1!70!black,line width=0.9pt,rounded corners=4pt,fill=#1!7,
               text width=28mm,minimum height=13mm,align=flush left,inner sep=5pt,inner ysep=7pt},
  rtitle/.style={fill=white,inner sep=1.5pt,font=\small\bfseries,text=#1!70!black,anchor=west},
  arr/.style={-{Stealth[length=2.3mm]},thick}
]
\node[rbox=orange] (formula) at (0,0)       {Branch deficiency formula};
\node[rbox=blue]   (small)   at (0,-2.4)    {Small branches};
\node[rbox=violet] (pre)     at (0,-4.8)    {Conjugacy bound; path spectra~\cite{Yueh05}};
\node[rbox=blue]   (one)     at (4.05,-1.2) {$\lambda=1$: stars, gaps mod~$3$};
\node[rbox=blue]   (irr)     at (4.05,-3.6) {$\lambda\notin\mathbb Z$: mod~$5$ and~$7$};
\node[rbox=red]    (main)    at (8.1,-2.4)  {Classification for multiplicity $n-d-2$};
\node[rbox=teal]   (rec)     at (12.15,0)   {Cases $n-d$ and $n-d-1$};
\node[rbox=teal]   (spec)    at (12.15,-2.4){Six admissible eigenvalues};
\node[rtitle=orange] at ([xshift=5pt]formula.north west) {Theorem~\ref{thm:branch}};
\node[rtitle=blue]   at ([xshift=5pt]small.north west)   {Lemma~\ref{lem:small}};
\node[rtitle=violet] at ([xshift=5pt]pre.north west)     {Lemmas~\ref{lem:arith}, \ref{lem:paths}};
\node[rtitle=blue]   at ([xshift=5pt]one.north west)     {Lemmas~\ref{lem:one}, \ref{lem:ext}};
\node[rtitle=blue]   at ([xshift=5pt]irr.north west)     {Lemmas~\ref{lem:irr}, \ref{lem:pert}};
\node[rtitle=red]    at ([xshift=5pt]main.north west)    {Theorem~\ref{thm:main}};
\node[rtitle=teal]   at ([xshift=5pt]rec.north west)     {Corollary~\ref{cor:recover}};
\node[rtitle=teal]   at ([xshift=5pt]spec.north west)    {Corollary~\ref{cor:spectral}};
\draw[arr] (formula.east) -- (rec.west);
\draw[arr] ([yshift=-3pt]formula.east) -- ([yshift=4pt]one.west);
\draw[arr] ([yshift=-8pt]formula.east) -- ([yshift=7pt]irr.west);
\draw[arr] ([yshift=4pt]small.east) -- ([yshift=-4pt]one.west);
\draw[arr] ([yshift=-4pt]small.east) -- (irr.west);
\draw[arr] (pre.east) -- ([yshift=-7pt]irr.west);
\draw[arr] (one.east) -- ([yshift=4pt]main.west);
\draw[arr] (irr.east) -- ([yshift=-4pt]main.west);
\draw[arr] (main.east) -- (spec.west);
\end{tikzpicture}
\end{center}

\section{Preliminaries}\label{sec:prelim}

\paragraph{Notation.}
\begin{enumerate}[label=(\arabic*)]
\item $T=(V,E)$ is a tree with $n$ vertices and diameter $d\ge2$. A vertex of degree one is \emph{pendant}, and a vertex of degree at least three is \emph{major}. A \emph{caterpillar} is a tree in which every vertex outside a diametral path is pendant. $S(\ell_1,\dots,\ell_s)$ denotes the spider with one major vertex and legs of lengths $\ell_1,\dots,\ell_s$.
\item $L_T=\operatorname{Diag}(\deg v)-A_T$ is the Laplacian matrix. For $X\subseteq V$, $L_T[X]$ is the principal submatrix on $X$, and $e_u$ is the standard basis vector at $u$.
\item Throughout, $P=v_0v_1\cdots v_d$ is a diametral path of $T$. Its end vertices $v_0,v_d$ are pendant in $T$.
\item A \emph{branch} is a component $C$ of $T-V(P)$. Since $T$ is a tree, exactly one vertex $r_C\in V(C)$, the \emph{root}, has a neighbour on $P$, and it has exactly one: $v_i$, the \emph{foot} of $C$. We say that $C$ is attached at $v_i$. Since $v_0,v_d$ are pendant, every foot lies in $\{v_1,\dots,v_{d-1}\}$.
\item For a real sequence $h=(h_1,\dots,h_\ell)$, $\operatorname{Tri}(h)$ is the symmetric tridiagonal matrix with diagonal $h$ and off-diagonal entries $-1$.
\end{enumerate}

\paragraph{Known results.}
\begin{enumerate}[label=(k\arabic*)]
\item \cite{DJ02} A symmetric matrix whose graph is $T$ has at least $d+1$ distinct eigenvalues. In particular $m_T(\lambda)\le n-d$.
\item \cite{GMS90} If $\mu>1$ is an integer Laplacian eigenvalue of a tree, then $m_T(\mu)=1$. The eigenvalue $0$ is simple.
\item A symmetric tridiagonal matrix with nonzero off-diagonal entries and order $\ell$ has nullity at most one: deleting its first row and last column leaves a triangular matrix with nonzero diagonal.
\end{enumerate}

\begin{lemma}\label{lem:arith}
Let $\lambda$ be a Laplacian eigenvalue of $T$ with $m=m_T(\lambda)=n-d-k\ge2$, and let $j=[\Q(\lambda):\Q]$. Then $(j-1)(m-1)\le k$.
\end{lemma}
\begin{proof}
The characteristic polynomial of $L_T$ is monic with integer coefficients. So the $j$ conjugates of $\lambda$ are eigenvalues of the same multiplicity $m$. They account for $jm$ eigenvalues counted with multiplicity, while the remaining eigenvalues are at most $n-jm$ in number. By (k1), $j+(n-jm)\ge d+1$, i.e.\ $j(m-1)\le n-d-1=m+k-1$.
\end{proof}

The following tridiagonal spectra are classical; see \cite{Yueh05}. We only prove the congruence consequences needed below.

\begin{lemma}\label{lem:paths}
Let $D_1=(1)$ and, for $\ell\ge2$, let $D_\ell=\operatorname{Tri}(2,\dots,2,1)$ have $\ell-1$ diagonal entries equal to $2$ followed by one entry equal to $1$, and for $L\ge1$ let $E_L=\operatorname{Tri}(2,\dots,2)$ be of order $L$. Then
\[
\spec D_\ell=\Bigl\{2-2\cos\tfrac{(2s-1)\pi}{2\ell+1}:1\le s\le\ell\Bigr\},\qquad \spec E_L=\Bigl\{2-2\cos\tfrac{s\pi}{L+1}:1\le s\le L\Bigr\}.
\]
Consequently:
\begin{enumerate}[label=\textup{(\alph*)}]
\item each root of $t^2-3t+1$, namely $2-2\cos(\pi/5)$ or $2-2\cos(3\pi/5)$, lies in $\spec D_\ell$ iff $\ell\equiv2\pmod5$, and in $\spec E_L$ iff $L\equiv4\pmod5$;
\item a root of $t^3-5t^2+6t-1$, i.e.\ $2-2\cos\frac{(2s-1)\pi}{7}$ for $s=1,2,3$, lies in $\spec D_\ell$ iff $\ell\equiv3\pmod7$;
\item neither root of $t^2-4t+1$, namely $2-2\cos(\pi/6)$ and $2-2\cos(5\pi/6)$, lies in $\spec D_\ell$.
\end{enumerate}
\end{lemma}

\begin{proof}[Proof of \textup{(a)--(c)}]
Since $\theta\mapsto2-2\cos\theta$ is injective on $(0,\pi)$, the value $2-2\cos\frac{(2s-1)\pi}{q}$ with $q\in\{5,7\}$ and $\gcd(2s-1,q)=1$ lies in $\spec D_\ell$ iff $\frac{2s-1}{q}=\frac{2s'-1}{2\ell+1}$ for some $s'$, iff $q\mid 2\ell+1$. This gives (a) for $D_\ell$ and (b). For $E_L$, $\frac{s'}{L+1}\in\{\frac15,\frac35\}$ iff $5\mid L+1$. For (c), $\frac16$ and $\frac56$ are not quotients of two odd integers.
\end{proof}


\section{Main tools: the branch deficiency formula and key lemmas}\label{sec:branch}

Fix $\lambda\in\R$ and a diametral path $P=v_0\cdots v_d$. For a branch $C$ with root $r=r_C$, put
\[
B_C=B_C(\lambda):=L_T[V(C)]-\lambda I=L_C+e_re_r^{\top}-\lambda I .
\]
This is the \emph{grounded} Laplacian of $C$ (grounded at its root), shifted by $\lambda$.

\begin{definition}\label{def:data}
\begin{enumerate}[label=(\roman*)]
\item $C$ is \emph{active} if some $w\in\ker B_C$ has $w(r_C)\ne0$, and \emph{inactive} otherwise.
\item If $C$ is inactive, then $e_{r}\perp\ker B_C$, so $e_r$ lies in the column space of the symmetric matrix $B_C$. We put $g_C:=e_r^{\top}y$, where $B_Cy=e_r$. This does not depend on the choice of $y$, since solutions differ by vectors of $\ker B_C$, which vanish at $r$.
\item $J(\lambda)=\{i:\ \text{some active branch is attached at }v_i\}\subseteq\{1,\dots,d-1\}$, and $c(\lambda)=\#\{i:\ i,i+1\in J(\lambda)\}$.
\item For $i\notin J(\lambda)$, put $\delta_i=\deg v_i-\lambda-\sum g_C$, the sum over the (inactive) branches attached at $v_i$.
\item Deleting $J(\lambda)$ from $\{0,1,\dots,d\}$ leaves maximal runs of consecutive integers, the \emph{intervals}. For an interval $I$, put $K_I=\operatorname{Tri}\bigl((\delta_i)_{i\in I}\bigr)$. Let $\nu(\lambda)$ be the number of intervals with $K_I$ nonsingular.
\end{enumerate}
\end{definition}

\begin{figure}[htbp]
\centering
\begin{tikzpicture}[
  x=0.95cm,
  y=0.95cm,
  every node/.style={font=\small},
  pathvertex/.style={
    circle,fill=black,inner sep=1.5pt
  },
  branchvertex/.style={
    circle,fill=red!75!black,inner sep=1.5pt
  }
]

\draw[line width=0.9pt] (0,0)--(9,0);

\draw[line width=0.5pt]
  (2,0)--(2,1)--(2,2);

\draw[line width=0.5pt]
  (6,0)--(6,1)
  (6,1)--(5.5,2)
  (6,1)--(6.5,2);

\foreach \i in {0,...,9}{
  \node[pathvertex] at (\i,0) {};
  \node[below=5pt,font=\footnotesize]
    at (\i,0) {$v_{\i}$};
}

\foreach \x/\y in {2/1,2/2,6/1,5.5/2,6.5/2}
  \node[branchvertex] at (\x,\y) {};

\node[left=5pt,font=\footnotesize]
  at (2,1) {$r_A$};

\node[right=5pt,font=\footnotesize]
  at (6,1) {$r_B$};

\node at (2,2.85) {$C_A$ (active)};
\node at (2,2.4) {$x_2=0$};

\node at (6,2.85) {$C_B$ (inactive)};
\node[font=\footnotesize] at (6,2.4)
  {$\delta_6=3-\lambda-g_{C_B}$};

\draw[decorate,decoration={brace,mirror,amplitude=3pt}]
  (0,-0.7)--(1,-0.7)
  node[midway,below=6pt] {$I_1$};

\draw[decorate,decoration={brace,mirror,amplitude=3pt}]
  (3,-0.7)--(9,-0.7)
  node[midway,below=6pt] {$I_2$};

\end{tikzpicture}
\caption{The branch decomposition in
Theorem~\ref{thm:branch} for
$\lambda=(3-\sqrt5)/2$.
The diametral path has black vertices and thicker
edges; vertices outside it are red.
The roots $r_A,r_B$ of branches $C_A,C_B$
have feet $v_2,v_6$, respectively.
Branch $C_A$ is active and forces $x_2=0$;
branch $C_B$ is nonsingular and hence inactive.
The braces identify $I_1=\{0,1\}$ and
$I_2=\{3,\ldots,9\}$, corresponding to the
matrices $K_{I_1}$ and $K_{I_2}$.
Here $d=9$.}
\label{fig:mech}
\end{figure}
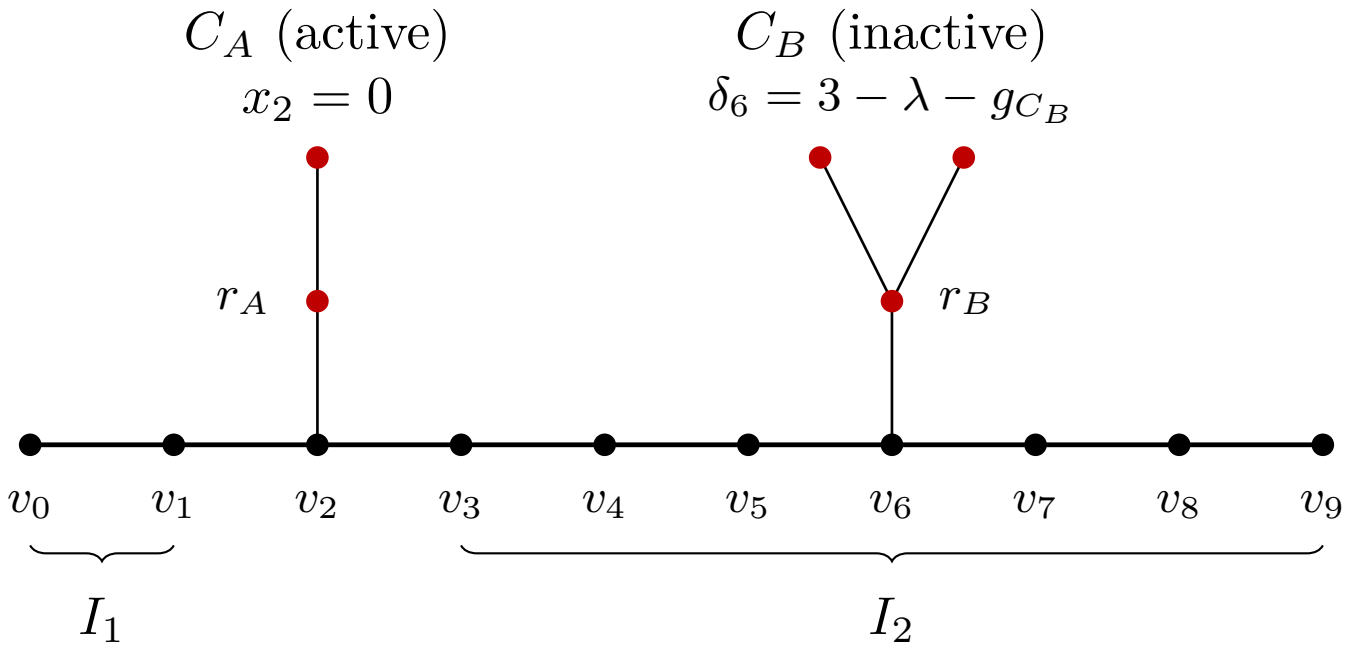

Figure~\ref{fig:mech} illustrates how an active
branch forces its foot value to vanish, splitting
the diametral path into intervals, while an
inactive branch modifies an interval diagonal.

The following identity is the main tool of our proof.
It expresses the deficiency as a sum of nonnegative
contributions from the branches and the intervals
of the diametral path.

\begin{theorem}\label{thm:branch}
For every tree $T$, every diametral path $P$ and every $\lambda\in\R$,
\[
n-d-m_T(\lambda)=\sum_{C}\rk B_C(\lambda)+c(\lambda)+\nu(\lambda),
\]
where the sum runs over all branches.
\end{theorem}

\begin{proof}
Throughout this proof, abbreviate
$J=J(\lambda)$, $c=c(\lambda)$ and $\nu=\nu(\lambda)$.
Write a vector $x\in\R^V$ as $x_i=x(v_i)$ for $0\le i\le d$ and $z_C=x|_{V(C)}$ for the branches. Put $x_{-1}=x_{d+1}=0$. Then $(L_T-\lambda I)x=0$ if and only if
\begin{equation}\label{eq:br}
B_Cz_C=x_i\,e_{r_C}\qquad\text{for every branch $C$ attached at $v_i$},
\end{equation}
\begin{equation}\label{eq:pa}
(\deg v_i-\lambda)\,x_i-x_{i-1}-x_{i+1}-\sum_{C\text{ at }v_i}z_C(r_C)=0\qquad(0\le i\le d).
\end{equation}

\emph{Step 1 (active feet vanish).} Let $C$ be active at $v_i$ and $w\in\ker B_C$ with $w(r_C)\ne0$. Multiplying \eqref{eq:br} by $w^\top$ gives $0=x_iw(r_C)$, so $x_i=0$. Hence $x_i=0$ for every $i\in J$, and then $z_C\in\ker B_C$ for every branch at such $v_i$.

If $i\notin J$, all branches at $v_i$ are inactive. Then \eqref{eq:br} gives $z_C=x_iy_C+w_C$ with $B_Cy_C=e_{r_C}$ and $w_C\in\ker B_C$, so $z_C(r_C)=x_ig_C$.

\emph{Step 2 (the equations split).} Let $\mathcal W=\bigoplus_C\ker B_C$, of dimension $\sum_C\nul B_C$. By Step~1, the eigenspace is parametrized, injectively and linearly, by the values $x_i$ ($i\notin J$) and a vector $w=(w_C)\in\mathcal W$. These are subject only to the following equations.
\begin{itemize}
\item For $i\notin J$, equation \eqref{eq:pa} becomes $\delta_ix_i-x_{i-1}-x_{i+1}=0$, with $x_j=0$ for $j\in J$. These are the systems $K_Ix_I=0$, one for each interval $I$.
\item For $i\in J$, equation \eqref{eq:pa} becomes $\varphi_i(w)=-x_{i-1}-x_{i+1}$, where $\varphi_i(w)=\sum_{C\text{ at }v_i}w_C(r_C)$.
\end{itemize}
Each $\varphi_i$ is a nonzero linear functional on
$\mathcal W$, because an active branch sits at $v_i$.
The functionals for distinct $i$ involve disjoint
branches, so they are linearly independent.
Thus the linear map
\[
\Phi:\mathcal W\longrightarrow\mathbb R^J,
\qquad
w\longmapsto\bigl(\varphi_i(w)\bigr)_{i\in J},
\]
is surjective.
Consequently, for each solution $(x_I)$ of the
interval systems, the admissible $w$ form a nonempty
affine subspace of $\mathcal W$ of dimension
$\dim\mathcal W-|J|$.
Therefore
\[
m_T(\lambda)=\sum_I\nul K_I+\sum_C\nul B_C-|J| .
\]

\emph{Step 3 (counting).} Since $J\subseteq\{1,\dots,d-1\}$, removing $J$ from $\{0,\dots,d\}$ leaves $1+|J|-c$ intervals. By (k3), each $K_I$ has nullity at most one, so $\sum_I\nul K_I=1+|J|-c-\nu$. This gives $m_T(\lambda)=1+\sum_C\nul B_C-c-\nu$. Since $n-d=1+\sum_C|V(C)|$ and $|V(C)|-\nul B_C=\rk B_C$, the formula follows.
\end{proof}

\begin{remark}
If $m_T(\lambda)=n-d-k$, then
Theorem~\ref{thm:branch} gives
\[
\sum_C\rk B_C(\lambda)\le k.
\]
This restriction is the starting point of the
classification.
The proof uses direct elimination along $P$,
related to the path reconstruction in \cite{GB26}
and the tree diagonalization procedure in \cite{JT11}.
The identity records the remaining constraints
through the nonnegative terms $c(\lambda)$
and $\nu(\lambda)$.
\end{remark}

We now record the rank and interval computations for the branches that occur in the proof of Theorem~\ref{thm:main}. The first lemma is a direct computation.

\begin{lemma}\label{lem:small}
\begin{enumerate}[label=\textup{(\alph*)}]
\item A single vertex $C=\{r\}$ has $B_C=(1-\lambda)$. For $\lambda=1$ it has rank $0$ and is active. For $\lambda\ne1$ it has rank $1$, is inactive, and $g_C=1/(1-\lambda)$.
\item A pendant path of length two, $C=\{r,w\}$ with $w$ pendant, has $B_C=\begin{psmallmatrix}2-\lambda&-1\\-1&1-\lambda\end{psmallmatrix}$, with determinant $\lambda^2-3\lambda+1$. It has rank $1$ and is active if $\lambda^2-3\lambda+1=0$ (with kernel vector $(1,2-\lambda)^\top$), and rank $2$ otherwise.
\end{enumerate}
\end{lemma}

For the eigenvalue $1$, the following lemma identifies
all nonsingleton branches whose rank contribution
can occur at deficiency two.

\begin{lemma}\label{lem:one}
Let $C$ be a branch with at least two vertices. Then $\rk B_C(1)\ge2$, with equality iff $C$ is a star $K_{1,t}$ ($t\ge1$) rooted at its centre.
\end{lemma}

\begin{proof}
Write $B=B_C(1)$. Its diagonal entry at $z\in V(C)$ is $\deg_C(z)+\ind{z=r}-1$. Choose a pendant vertex $w\ne r$ of $C$ and its neighbour $u$. The submatrix on $\{u,w\}$ is $\begin{psmallmatrix}*&-1\\-1&0\end{psmallmatrix}$, so $\rk B\ge2$.

Suppose $\rk B=2$. Then the rows of $u$ and $w$ span the row space, and row $w$ equals $-e_u^\top$. For $z\notin\{u,w\}$, write row $z$ as $\alpha\,(\text{row }u)+\beta\,(\text{row }w)$. Its entry in column $w$ is $0=-\alpha$. So row $z$ is a multiple of $e_u^\top$: $z$ has diagonal entry $0$ and is adjacent only to $u$. Thus every vertex other than $u$ is a pendant vertex of $C$ adjacent to $u$, and it is not the root, since the root's diagonal entry is $\deg_C(r)\ge1$. Hence $C$ is a star centred at $u=r$. Conversely, for such a star, $B_C(1)=\begin{psmallmatrix}t&-\mathbf 1^\top\\-\mathbf 1&0\end{psmallmatrix}$ has rank $2$.
\end{proof}

By Lemma~\ref{lem:one}, at $\lambda=1$ and deficiency at most two, the only branches are single vertices and at most one star rooted at its centre. The next lemma computes $c(1)+\nu(1)$ in this situation.

\begin{lemma}\label{lem:ext}
Let $\lambda=1$ and suppose every branch is either a single vertex or a star $K_{1,t}$ ($t\ge1$) rooted at its centre, with at most one star. Let $J$ be the set of feet of the single-vertex branches, $J^*=J\cup\{-2,d+2\}$, and let $i$ be the foot of the star, if there is one. Then $c(1)+\nu(1)$ equals the number of bad gaps of $J^*$, where:
\begin{itemize}
\item if there is no star, or if $i\notin(a,b)$,
the gap $(a,b)$ is bad iff
$b-a\not\equiv0\pmod3$;
\item if a star is present and $a<i<b$,
the gap $(a,b)$ is bad unless
$(i-a,b-i)\equiv(0,0)$ or $(2,2)\pmod3$.
\end{itemize}
\end{lemma}

\begin{proof}
By Lemma~\ref{lem:small}(a), the single vertices are active. A star $K_{1,t}$ rooted at its centre has
$B_C(1)=\begin{psmallmatrix}t&-\mathbf 1^\top\\-\mathbf 1&0\end{psmallmatrix}$. Every kernel vector has root entry $0$, so the star is inactive. The solution of $B_C(1)y=e_r$ has $y(r)=0$ (look at the rows of the leaves), so $g_C=0$. Thus $J(1)=J$, and for $j\notin J$ we have $\delta_j=\deg v_j-1$, which is $0$ at $j\in\{0,d\}$, $2$ at $j=i$, and $1$ otherwise.

A gap $(a,b)$ with $b=a+1$ consists of two adjacent real indices of $J$. It contributes $1$ to $c$, and $b-a=1$ is not divisible by $3$. Now let $b\ge a+2$. The gap then contains one interval $I$, whose indices are those of $\{a+1,\dots,b-1\}$ lying in $\{0,\dots,d\}$.

\emph{Virtual extension.} Extend $P$ by virtual vertices $v_{-2},v_{-1}$ and $v_{d+1},v_{d+2}$, and use the diagonal value $1$ at all virtual and end positions. If $a=-2$, the kernel vectors of $K_I$ correspond bijectively to those of the extended matrix on $\{-1,\dots,b-1\}$, via $x_{-1}:=x_0$. Indeed, the extended row $-1$ reads $x_{-1}-x_0=0$, and the extended row $0$ reads $x_0-x_{-1}-x_1=-x_1$, which is the original row $0$. The end $b=d+2$ is treated symmetrically, via $x_{d+1}:=x_d$. If $J=\emptyset$, the single gap $(-2,d+2)$ meets both ends of $P$. In this case both extensions are made simultaneously, with $x_{-1}=x_0$ and $x_{d+1}=x_d$, and the kernel vectors of $K_{\{0,\dots,d\}}$ correspond bijectively to those of the extended matrix on $\{-1,\dots,d+1\}$. So in all cases, $K_I$ is singular iff the sequence
\[
x_a=0,\quad x_{a+1}=1,\quad x_{m+1}=h_mx_m-x_{m-1}
\]
satisfies $x_b=0$. Here $h_m=2$ if a star is present and $m=i$ is its foot, and $h_m=1$ otherwise; in particular, $h_m=1$ for every $m$ when no star is present.

Let $s(m)$ be the solution of $s(m+1)=s(m)-s(m-1)$ with $s(0)=0$, $s(1)=1$. Thus $s(m)=0$ if $3\mid m$, and $s(m)=(-1)^{\lfloor m/3\rfloor}$ otherwise. Without the star, $x_{a+m}=s(m)$, so $K_I$ is singular iff $3\mid b-a$. With the star at $i=a+p$, the sequence $s(m)+s(p)\,s(m-p)$ ($m\ge p$) satisfies the same recurrence and the same values at $m=p,p+1$ as $x_{a+m}$. So $K_I$ is singular iff, with $q=b-i$,
\[
s(p+q)+s(p)s(q)=0 .
\]
If $3\mid p$, this reads $s(q)=0$, i.e.\ $3\mid q$. If $3\nmid p$ and $3\mid q$, it reads $s(p)=0$, which is false. If $p=3\alpha+\epsilon$ and $q=3\gamma+\eta$ with $\epsilon,\eta\in\{1,2\}$, then $s(p)s(q)=(-1)^{\alpha+\gamma}$, and:
\begin{itemize}
\item for $\epsilon=\eta=1$, $s(p+q)=(-1)^{\alpha+\gamma}$, so the equation fails;
\item for $\epsilon+\eta=3$, $s(p+q)=0$, so the equation fails;
\item for $\epsilon=\eta=2$, $s(p+q)=(-1)^{\alpha+\gamma+1}$, so the equation holds.
\end{itemize}
Hence $K_I$ is singular iff $(p,q)\equiv(0,0)$ or $(2,2)\pmod3$. Since $\nu$ counts the nonsingular $K_I$, the lemma follows.
\end{proof}

For caterpillars, Theorem~\ref{thm:branch} and Lemma~\ref{lem:ext} give the multiplicity of the eigenvalue $1$ in closed form; compare the reductions in \cite{GMS90,ACPR15}.

\begin{corollary}[Caterpillar formula]\label{cor:cat}
If $T$ is a caterpillar, then $m_T(1)=n-d-\beta(T)$.
In particular, $m_T(1)=n-d$ if and only if every gap is good.
\end{corollary}
\begin{proof}
Every branch is a single vertex, so $\rk B_C(1)=0$ for every branch $C$. Apply Theorem~\ref{thm:branch} and Lemma~\ref{lem:ext}.
\end{proof}

For nonintegral eigenvalues, algebraic conjugacy
restricts both the orders and the ranks of the branches.
The following lemma records the restrictions needed
in the classification.

\begin{lemma}\label{lem:irr}
Let $\lambda$ be a nonintegral Laplacian eigenvalue
of $T$, and put $j=[\Q(\lambda):\Q]\ge2$.
For every branch $C$:
\begin{enumerate}[label=\textup{(\alph*)}]
\item $\rk B_C(\lambda)\ge1$ and $j\cdot\nul B_C(\lambda)\le|V(C)|$; in particular $\rk B_C\ge|V(C)|/2$;
\item if $|V(C)|=4$, then $\nul B_C(\lambda)\le1$;
\item if $|V(C)|=3$ and $\rk B_C(\lambda)=2$,
then either $C$ is a pendant path of length three
and $\lambda$ is a root of $t^3-5t^2+6t-1$,
or $C$ is a star $K_{1,2}$ rooted at its centre
and $\lambda=2\pm\sqrt3$.
In the first case, $C$ is active.
\end{enumerate}
\end{lemma}

\begin{proof}
(a) Let $s=|V(C)|$ and $h=\nul B_C(\lambda)$. If $h=0$, the claims are trivial. If $h\ge1$, then $\lambda$ is an eigenvalue of multiplicity $h$ of the integer matrix $L_C+e_re_r^\top=B_C(\lambda)+\lambda I$. As in the proof of Lemma~\ref{lem:arith}, its $j$ conjugates have the same multiplicity, so $jh\le s$. Hence $\rk B_C(\lambda)=s-h\ge\frac{j-1}{j}\,s\ge\frac s2>0$.

(b) Suppose $|V(C)|=4$ and $\nul B_C\ge2$. By (a), $j=2$ and the characteristic polynomial of $L_C+e_re_r^\top$ is $(t^2-at+b)^2$. Its trace is then the even number $2a$. But the trace equals $2|E(C)|+1=7$.

(c) The two rooted trees of order three give
\[
L_C+e_re_r^\top=\begin{pmatrix}2&-1&0\\-1&2&-1\\0&-1&1\end{pmatrix}=D_3
\quad\text{or}\quad
\begin{pmatrix}3&-1&-1\\-1&1&0\\-1&0&1\end{pmatrix},
\]
with characteristic polynomials $t^3-5t^2+6t-1$ and $(t-1)(t^2-4t+1)$. The cubic polynomial is irreducible over $\Q$:
its only possible rational roots are $1$ and $-1$,
and neither is a root. An eigenvector of the irreducible tridiagonal matrix $D_3$ has nonzero first entry, so the pendant path is active.
\end{proof}

Finally, the following lemma treats the interval matrix that arises when an inactive pendant vertex lies on an interval at $\lambda=(3\pm\sqrt5)/2$.

\begin{lemma}\label{lem:pert}
Let $\lambda^2-3\lambda+1=0$, and for $1\le p<\ell$ let
\[
K_{\ell,p}=\operatorname{Tri}(1-\lambda,\,2-\lambda,\dots,2-\lambda)+(\lambda-1)\,e_pe_p^\top
\]
be of order $\ell$, with indices $0,\dots,\ell-1$. Then $K_{\ell,p}$ is singular iff
\[
(\ell,p)\equiv(1,0),\ (1,3)\ \text{or}\ (2,2)\pmod5 .
\]
\end{lemma}

\begin{proof}
Let $U_j$ be the continuant of
$\operatorname{Tri}(2-\lambda,\dots,2-\lambda)$
of order $j$, with $U_0=1$ and $U_{-1}=0$.
For $j\ge1$, let $F_j$ be the determinant of
$\operatorname{Tri}(1-\lambda,2-\lambda,\dots,2-\lambda)$
of order $j$, and set $F_0=1$.
Then $F_j=U_j-U_{j-1}$ for every $j\ge0$. Expanding along row $p$, using linearity in a single diagonal entry,
\[
\det K_{\ell,p}=F_\ell+(\lambda-1)\,F_p\,U_{\ell-p-1}.
\]
The transfer matrix $\begin{psmallmatrix}2-\lambda&-1\\1&0\end{psmallmatrix}$ has eigenvalues $e^{\pm i\theta}$ with $\theta\in\{\frac\pi5,\frac{3\pi}5\}$, so its fifth power is $-I$. Hence $U_{j+5}=-U_j$ and $F_{j+5}=-F_j$. Using $\lambda^2=3\lambda-1$:
\[
\begin{array}{c|ccccc}
j&0&1&2&3&4\\\hline
U_j&1&2-\lambda&2-\lambda&1&0\\
F_j&1&1-\lambda&0&\lambda-1&-1
\end{array}
\]
To make the residue calculation explicit, put
\[
a\equiv\ell\pmod5,\qquad b\equiv p\pmod5,
\qquad 0\le a,b\le4.
\]
The preceding recurrences imply
\[
\det K_{\ell+5,p}=-\det K_{\ell,p},
\qquad
\det K_{\ell+5,p+5}=-\det K_{\ell,p}.
\]
Consequently,
\[
\Delta_{a,b}:=
(-1)^{\lfloor\ell/5\rfloor}\det K_{\ell,p}
\]
depends only on $a$ and $b$.
Substitution into the determinant identity, followed by
reduction using $\lambda^2=3\lambda-1$, gives
\[
\begin{array}{c|ccccc}
a\backslash b
&0&1&2&3&4\\ \hline
0&1&\lambda+1&1&\lambda&\lambda\\
1&0&1-\lambda&1-\lambda&0&-\lambda\\
2&-1&-\lambda&0&-\lambda&-1\\
3&\lambda-2&2\lambda-2&\lambda-1&
  \lambda-1&2\lambda-2\\
4&\lambda-2&\lambda-2&-1&\lambda-1&-1
\end{array}
\]
Since $\lambda$ is irrational, every displayed nonzero
linear expression in $\lambda$ is nonzero.
Thus the determinant vanishes precisely when
\[
(a,b)\in\{(1,0),(1,3),(2,2)\},
\]
which proves the assertion.
\end{proof}


\section{Proof of Theorem~\ref{thm:main}}\label{sec:proof}

We treat integral and nonintegral eigenvalues separately; in both cases the branch deficiency formula reduces the problem to the lemmas of Section~\ref{sec:branch}.

\begin{proof}

If $n=d+3$, then $m_T(0)=1=n-d-2$ gives the existence assertion; the assertions for individual families follow from the sufficiency calculations below. For necessity in the remaining case $n\ge d+4$, assume $m=m_T(\lambda)=n-d-2\ge2$ and fix a diametral path $P$. By Theorem~\ref{thm:branch},
\begin{equation}\label{eq:budget}
\sum_C\rk B_C(\lambda)+c(\lambda)+\nu(\lambda)=2 .
\end{equation}
Let $r=n-d-1=\sum_C|V(C)|$ be the number of vertices off $P$.

\paragraph{Case A: $\lambda\in\Z$.}
By (k2), $\lambda=1$. By Lemmas~\ref{lem:small}(a) and~\ref{lem:one}, single-vertex branches have rank $0$, and every other branch has rank at least $2$, with equality only for a star rooted at its centre. By \eqref{eq:budget}, one of the following holds.
\begin{itemize}
\item All branches are single vertices. Then $T$ is a caterpillar, and $c+\nu=2$ means $\beta(T)=2$ by Lemma~\ref{lem:ext}. This is $\Theta_1$.
\item There is exactly one branch with more than one vertex, a star rooted at its centre $w$, and $c=\nu=0$. Then $w$ is the only internal vertex outside $P$, and by Lemma~\ref{lem:ext}, $c=\nu=0$ is exactly the gap condition of $\Theta_2$.
\end{itemize}
Conversely, for $T\in\Theta_1\cup\Theta_2$, Lemma~\ref{lem:ext} and Theorem~\ref{thm:branch} give $n-d-m_T(1)=2$.

\paragraph{Case B: $\lambda\notin\Z$.}
Let $j=[\Q(\lambda):\Q]\ge2$. Lemma~\ref{lem:arith} with $k=2$ gives $(j-1)(m-1)\le2$, so
\[
(j,m)\in\{(2,2),(3,2),(2,3)\},\qquad r=m+1\in\{3,4\}.
\]
By Lemma~\ref{lem:irr}(a), every branch $C$ satisfies
\[
\rk B_C(\lambda)\ge
\max\left\{1,\left\lceil\frac{|V(C)|}{2}\right\rceil\right\}.
\]
Together with \eqref{eq:budget}, this leaves the
following possibilities.

\emph{If $r=3$.}
There cannot be three branches, since each contributes
at least one to the rank sum.
Hence the branch orders are either $\{3\}$ or $\{2,1\}$.
In the first case, the branch has rank at least two;
in the second, both branches have rank at least one.

\emph{If $r=4$.}
There cannot be three or more branches.
A single branch of order four is excluded by
Lemma~\ref{lem:irr}(b), since its rank is at least three.
If there are two branches, their orders are either
$\{3,1\}$ or $\{2,2\}$.
The first possibility contributes at least $2+1=3$
to the rank sum and is therefore impossible.
Thus only $\{2,2\}$ remains, and both branches have
rank at least one.

Consequently, the complete list of branch-order
multisets is
\[
\begin{cases}
\{3\}\ \text{or}\ \{2,1\},& r=3,\\
\{2,2\},& r=4.
\end{cases}
\]
In each case the branch ranks sum to at least two.
Equation~\eqref{eq:budget} therefore forces
\[
\sum_C\rk B_C(\lambda)=2,
\qquad c(\lambda)=\nu(\lambda)=0.
\]
In particular, every interval matrix is singular.

\paragraph{B1: one branch of order three.} It has rank $2$. By Lemma~\ref{lem:irr}(c), either:
\begin{itemize}
\item it is a pendant path of length three, active at its foot $v_i$, and $\lambda$ is a root of $t^3-5t^2+6t-1$. The intervals are $\{0,\dots,i-1\}$ and $\{i+1,\dots,d\}$, with matrices $D_i-\lambda I$ and $D_{d-i}-\lambda I$ up to reversal. By Lemma~\ref{lem:paths}(b), both are singular iff $i\equiv d-i\equiv3\pmod7$. So $T=S(3,i,d-i)\in\Theta_3$; or
\item it is $K_{1,2}$ rooted at its centre, with $\lambda=2\pm\sqrt3$. A kernel vector $(1-\lambda,1,1)$ of $B_C$ has nonzero root entry, so the branch is active, and the intervals are again $D_i-\lambda I$ and $D_{d-i}-\lambda I$. By Lemma~\ref{lem:paths}(c), they are never singular, a contradiction.
\end{itemize}

\paragraph{B2: branches of orders two and one.} Both have rank $1$. By Lemma~\ref{lem:small}, $\lambda^2-3\lambda+1=0$, the pendant path of length two at $v_i$ is active, and the pendant vertex at $v_j$ is inactive with $g=1/(1-\lambda)$. So $J(\lambda)=\{i\}$.
\begin{itemize}
\item If $j=i$, the intervals are $D_i-\lambda I$ and $D_{d-i}-\lambda I$, which gives $\Theta_5$(a).
\item If $j<i$, the right interval is $\{i+1,\dots,d\}$, with matrix $D_{d-i}-\lambda I$ up to reversal, so $d-i\equiv2\pmod5$. The left interval is $\{0,1,\dots,i-1\}$. We index it from $v_0$, so that its row $k$ corresponds to $v_k$ for $0\le k\le i-1$. Its diagonal entries are $1-\lambda$ at $v_0$ and $2-\lambda$ at $v_k$ for $1\le k\le i-1$, $k\ne j$, while at $v_j$ the entry is
\[
3-\lambda-\frac1{1-\lambda}=(2-\lambda)+(\lambda-1),
\]
using $\lambda^2=3\lambda-1$. So the left matrix is $K_{\ell,p}$ of Lemma~\ref{lem:pert} with $\ell=i$ and $p=j$, where $1\le j<i$. This gives $\Theta_5$(b).
\item If $j>i$, reverse $P$, that is, relabel $v_k$ as $v_{d-k}$ for $0\le k\le d$. This sends $(i,j)$ to $(i',j')=(d-i,d-j)$, and now $j'<i'$. The previous case applied to $(i',j')$ gives $d-i'=i\equiv2\pmod5$ and $(d-i,d-j)\equiv(1,0),\,(1,3)$ or $(2,2)\pmod5$. This is $\Theta_5$(c).
\end{itemize}

\paragraph{B3: two branches of order two.} Both have rank $1$, so $\lambda^2-3\lambda+1=0$, and both are active, at $v_i$ and $v_j$ with $i\le j$.
\begin{itemize}
\item If $j=i+1$, then $c=1$, which is impossible.
\item If $j=i$, the intervals are $D_i-\lambda I$ and $D_{d-i}-\lambda I$.
\item If $j\ge i+2$, there is a third interval $\{i+1,\dots,j-1\}$ with matrix $E_{j-i-1}-\lambda I$.
\end{itemize}
By Lemma~\ref{lem:paths}(a), all are singular iff $i\equiv2$, $d-j\equiv2$ and $j-i\equiv0\pmod5$. This is $\Theta_4$.

\paragraph{Converse.} For $T\in\Theta_3\cup\Theta_4\cup\Theta_5$ and the stated $\lambda$, the same computations show that the branch ranks sum to $2$ and all interval matrices are singular. Theorem~\ref{thm:branch} then gives deficiency $2$. Finally, $n=d+4$ in $\Theta_3,\Theta_5$ and $n=d+5$ in $\Theta_4$ give the stated multiplicities. \end{proof}

\begin{remark}\label{rem:structure}
The five classes need not be pairwise disjoint,
since a tree can have different eigenvalues with
the required multiplicity.
For example, the spider $S(7,7,2,1)$ belongs to
both $\Theta_2$ and $\Theta_5$.
It has $n=18$, $d=14$, and
\[
m_T(1)=
m_T\left(\frac{3-\sqrt5}{2}\right)=
m_T\left(\frac{3+\sqrt5}{2}\right)=2.
\]
Thus the classification describes the possible
tree--eigenvalue pairs without requiring the
underlying tree families to be disjoint.
\end{remark}


\section{Applications of the branch deficiency formula}\label{sec:results}

In this section, we derive two further consequences of Theorems~\ref{thm:main} and~\ref{thm:branch}. First, we show that only six values can occur as Laplacian eigenvalues of multiplicity $n-d-2\ge2$, and we give a representative tree from each class $\Theta_1,\dots,\Theta_5$. Second, we show that the branch deficiency formula also gives a unified proof of the known characterizations for multiplicities $n-d$ and $n-d-1$.

\subsection{Six admissible eigenvalues}\label{sec:examples}

We first prove the following corollary and then give one representative tree from each class.

\begin{corollary}\label{cor:spectral}
If $T$ is a tree with a Laplacian eigenvalue $\lambda$ of multiplicity $n-d-2\ge2$, then
\[
\lambda\in\Bigl\{\,1,\ \tfrac{3-\sqrt5}{2},\ \tfrac{3+\sqrt5}{2},\ 2-2\cos\tfrac{\pi}{7},\ 2-2\cos\tfrac{3\pi}{7},\ 2-2\cos\tfrac{5\pi}{7}\,\Bigr\}.
\]
Each value occurs for infinitely many trees.
\end{corollary}

\begin{proof}
The inclusion follows from Theorem~\ref{thm:main}.
For $\lambda=1$, attach $t\ge3$ pendant vertices
to the middle vertex of $P_5$.
Then $n=t+5$, $d=4$, and
$J^*=\{-2,2,6\}$ has two bad gaps.
Thus $m_T(1)=t-1=n-d-2$.

For each integer $a\ge0$, the spider
$S(3,3,7a+3)\in\Theta_3$ has
$n=7a+10$ and $d=7a+6$.
Each of the three cubic eigenvalues therefore
has multiplicity two.

Similarly,
$S(2,2,2,5a+2)\in\Theta_4$ has
$n=5a+9$ and $d=5a+4$,
so both quadratic eigenvalues have multiplicity three.
Within each sequence, the orders increase strictly
with the parameter.
Hence every listed value occurs for infinitely
many pairwise nonisomorphic trees.
\end{proof}

\begin{figure}[htbp]
\centering
\begin{tikzpicture}[
  x=0.6cm,
  y=0.6cm,
  every node/.style={font=\small},
  realvertex/.style={
    circle,fill=black,inner sep=1.5pt
  },
  branchvertex/.style={
    circle,fill=red!75!black,inner sep=1.5pt
  }
]

\begin{scope}

\draw[line width=0.9pt] (0,0)--(6,0);
\draw[line width=0.5pt]
  (1,0)--(0.6,1)
  (1,0)--(1.4,1)
  (3,0)--(3,1);

\foreach \i in {0,...,6}
  \node[realvertex] at (\i,0) {};

\foreach \x/\y in {0.6/1,1.4/1,3/1}
  \node[branchvertex] at (\x,\y) {};

\foreach \i in {0,1,3,6}
  \node[below=4pt,font=\footnotesize]
    at (\i,0) {$v_{\i}$};

\node at (3,-1.25)
  {$(a)\ T_1\in\Theta_1$};

\end{scope}

\begin{scope}[shift={(8.5,0)}]

\draw[line width=0.9pt] (0,0)--(6,0);
\draw[line width=0.5pt]
  (3,0)--(3,1)
  (3,1)--(2.5,2)
  (3,1)--(3.5,2);

\foreach \i in {0,...,6}
  \node[realvertex] at (\i,0) {};

\foreach \x/\y in {3/1,2.5/2,3.5/2}
  \node[branchvertex] at (\x,\y) {};

\foreach \i in {0,3,6}
  \node[below=4pt,font=\footnotesize]
    at (\i,0) {$v_{\i}$};

\node[right=4pt,font=\footnotesize]
  at (3,1) {$r$};

\node at (3,-1.25)
  {$(b)\ T_2\in\Theta_2$};

\end{scope}

\begin{scope}[shift={(17,0)}]

\draw[line width=0.9pt] (0,0)--(6,0);
\draw[line width=0.5pt]
  (3,0)--(3,1)--(3,2)--(3,3);

\foreach \i in {0,...,6}
  \node[realvertex] at (\i,0) {};

\foreach \j in {1,2,3}
  \node[branchvertex] at (3,\j) {};

\foreach \i in {0,3,6}
  \node[below=4pt,font=\footnotesize]
    at (\i,0) {$v_{\i}$};

\node at (3,-1.25)
  {$(c)\ T_3\in\Theta_3$};

\end{scope}

\begin{scope}[shift={(4,-5.6)}]

\draw[line width=0.9pt] (0,0)--(4,0);
\draw[line width=0.5pt]
  (2,0)--(1.5,1)--(1.2,2)
  (2,0)--(2.5,1)--(2.8,2);

\foreach \i in {0,...,4}
  \node[realvertex] at (\i,0) {};

\foreach \x/\y in {1.5/1,1.2/2,2.5/1,2.8/2}
  \node[branchvertex] at (\x,\y) {};

\foreach \i in {0,2,4}
  \node[below=4pt,font=\footnotesize]
    at (\i,0) {$v_{\i}$};

\node at (2,-1.25)
  {$(d)\ T_4\in\Theta_4$};

\end{scope}

\begin{scope}[shift={(13,-5.6)}]

\draw[line width=0.9pt] (0,0)--(4,0);
\draw[line width=0.5pt]
  (2,0)--(1.55,1)--(1.55,2)
  (2,0)--(2.5,1);

\foreach \i in {0,...,4}
  \node[realvertex] at (\i,0) {};

\foreach \x/\y in {1.55/1,1.55/2,2.5/1}
  \node[branchvertex] at (\x,\y) {};

\foreach \i in {0,2,4}
  \node[below=4pt,font=\footnotesize]
    at (\i,0) {$v_{\i}$};

\node at (2,-1.25)
  {$(e)\ T_5\in\Theta_5$};

\end{scope}

\end{tikzpicture}
\caption{Representatives $T_i\in\Theta_i$,
$1\le i\le5$.
In each panel, the chosen diametral path is drawn
horizontally with black vertices and thicker edges.
Vertices outside this path are red.
Labels identify attachment feet and path endpoints.
In panel (b), $r$ is the root of the attached star,
whose foot is $v_3$.
The corresponding eigenvalues and multiplicities
are given in the preceding example.}
\label{fig:examples}
\end{figure}
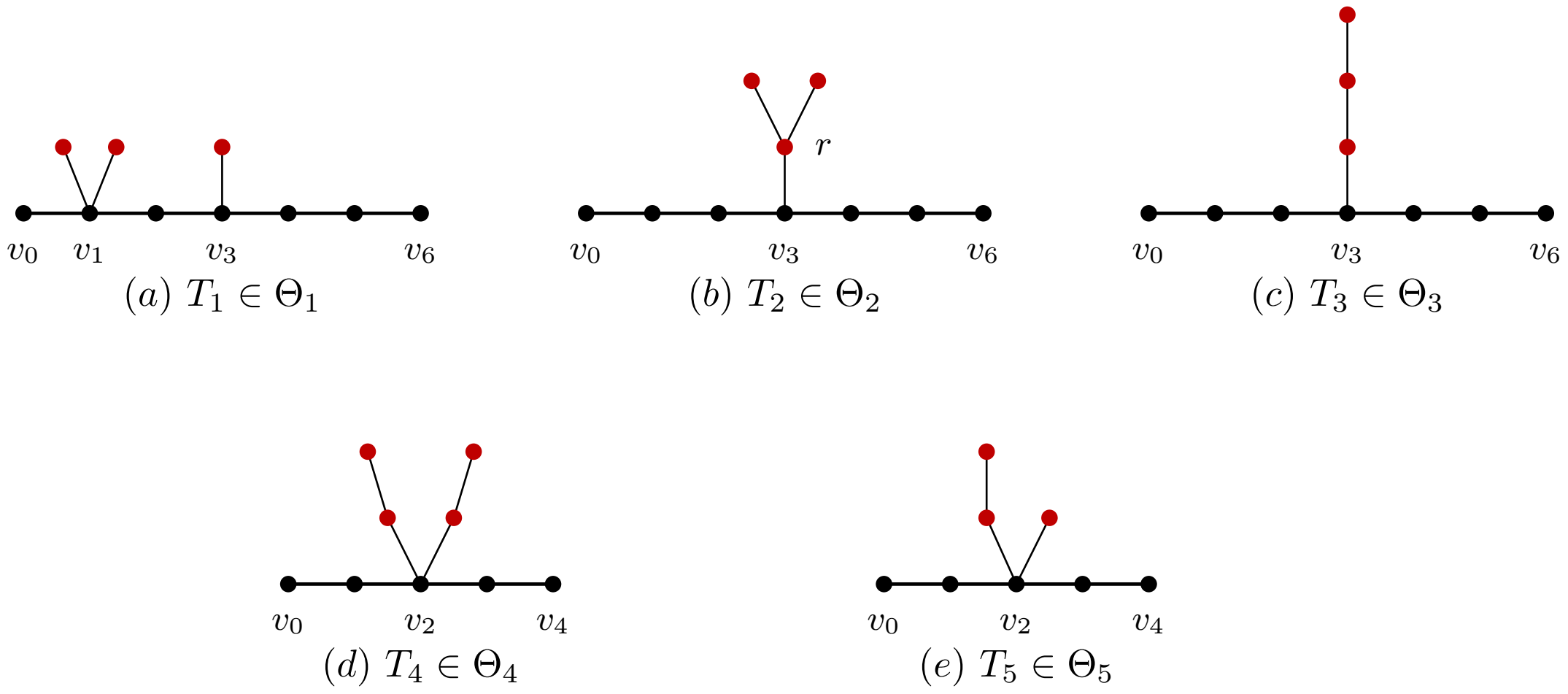

\begin{example}
Figure~\ref{fig:examples} shows one tree from each class.
Their stated multiplicities follow from
Theorem~\ref{thm:main}.
\begin{itemize}
\item $T_1\in\Theta_1$: $P_7$ ($d=6$) with two pendant vertices at $v_1$ and one at $v_3$. Here $J^*=\{-2,1,3,8\}$ has gaps $3,2,5$, two of which are bad. So $n=10$ and $m_{T_1}(1)=2$.
\item $T_2\in\Theta_2$: $P_7$ with a star $K_{1,2}$ whose centre is adjacent to $v_3$. Here $J^*=\{-2,8\}$ and $(i-a,b-i)=(5,5)\equiv(2,2)$. So $n=10$ and $m_{T_2}(1)=2$.
\item $T_3=S(3,3,3)\in\Theta_3$: $n=10$, $d=6$, and each of the three cubic eigenvalues has multiplicity $2$.
\item $T_4=S(2,2,2,2)\in\Theta_4$ (with $i=j=2$): $n=9$, $d=4$, and $\frac{3\pm\sqrt5}2$ have multiplicity $3$.
\item $T_5=S(2,2,2)$ with one extra pendant vertex at its centre, in $\Theta_5$(a): $n=8$, $d=4$, and $\frac{3\pm\sqrt5}2$ have multiplicity $2$.
\end{itemize}
The spectra of the examples $T_4$ and $T_5$
are also special cases of
\cite[Propositions~3.1 and~3.2]{ADF20},
respectively.
\end{example}

\subsection{A unified proof for multiplicities $n-d$ and $n-d-1$}\label{sec:recover}

\begin{corollary}[{\cite{XLYS20}, \cite[Theorems~1 and~2]{BLG27}}]\label{cor:recover}
Let $T$ be a tree that is not a path.
\begin{enumerate}[label=\textup{(\alph*)}]
\item $m_T(\lambda)=n-d$ iff $T$ is a caterpillar, $\lambda=1$, and all gaps of $J^*$ are good.
\item Suppose $n\ge d+3$.
Then $m_T(\lambda)=n-d-1$ if and only if either
$T$ is a caterpillar with $\beta(T)=1$ and $\lambda=1$,
or
\[
T=S(2,\ell_1,\ell_2),\qquad
\ell_1\equiv\ell_2\equiv2\pmod5,\qquad
\lambda\in
\left\{\frac{3-\sqrt5}{2},\frac{3+\sqrt5}{2}\right\}.
\]
\end{enumerate}
\end{corollary}

\begin{proof}
Let $k=n-d-m_T(\lambda)$.
By Theorem~\ref{thm:branch},
\[
\sum_C\rk B_C(\lambda)\le k.
\]

(a) Here $k=0$, so every branch has rank $0$. Then each branch is a single vertex with $1-\lambda=0$: $T$ is a caterpillar, $\lambda=1$, and $c+\nu=0$. Conversely, use Corollary~\ref{cor:cat}.

(b) Here $k=1$ and $m=m_T(\lambda)\ge2$.
If $\lambda\in\Z$, then $\lambda=1$ by (k2).
By Lemma~\ref{lem:one}, every nonsingleton branch
has rank at least two.
Hence all branches are single vertices.
Corollary~\ref{cor:cat} then gives $\beta(T)=1$.

Suppose that $\lambda\notin\Z$.
Put $j=[\Q(\lambda):\Q]\ge2$.
Lemma~\ref{lem:arith} gives
\[
(j-1)(m-1)\le1.
\]
Therefore $j=m=2$, and
\[
n=d+3,\qquad |V(T)\setminus V(P)|=2.
\]
Every branch has positive rank, since its shifted
diagonal entries are nonzero.
The branch deficiency formula permits total branch
rank at most one, so these two vertices form a
single branch of rank one.
A rooted tree of order two is a pendant path
of length two.
By Lemma~\ref{lem:small}(b),
\[
\lambda^2-3\lambda+1=0,
\]
and the branch is active at its foot $v_i$.

Its rank contribution is one, so the branch
deficiency formula forces $c=\nu=0$.
The two interval matrices are, up to reversal,
$D_i-\lambda I$ and $D_{d-i}-\lambda I$.
By Lemma~\ref{lem:paths}(a), both are singular
exactly when
\[
i\equiv d-i\equiv2\pmod5.
\]
This gives the stated spider family.

Conversely, the caterpillar condition gives
deficiency one by Corollary~\ref{cor:cat}.
For the stated spiders, the branch has rank one
and both interval matrices are singular, so
Theorem~\ref{thm:branch} gives deficiency one.
\end{proof}

In part~\textup{(a)}, write
$J=\{i_1<\cdots<i_s\}$.
The good-gap condition is equivalent to
\[
i_1\equiv1,\qquad d-i_s\equiv1,\qquad
i_{j+1}-i_j\equiv0\pmod3
\quad(1\le j<s).
\]
This is the pendant-distance description in \cite{BLG27}.


\section{Concluding remarks}\label{sec:open}

The branch deficiency identity also restricts
the possible structures for larger deficiencies.
If a nonintegral Laplacian eigenvalue satisfies
$m_T(\lambda)=n-d-k$, then
Lemma~\ref{lem:irr}(a) gives
\[
\sum_C |V(C)|
\le 2\sum_C\rk B_C(\lambda)
\le2k.
\]
For $\lambda=1$, Lemma~\ref{lem:one} shows that
there are at most $\lfloor k/2\rfloor$
nonsingleton branches.
Their orders need not be bounded.
Extending the classification to larger deficiencies
therefore requires further analysis of rooted
trees with small grounded rank.

For graphs with cycles, a component outside a
diametral path can have several attachments to
the path.
The branch deficiency formula consequently does
not apply directly in its present form.
The characterization of Gupta and Balaji
\cite{GB26} for multiplicity $n-d$ suggests
the following direction.

\begin{problem}
For $k\in\{1,2\}$, characterize the connected
simple graphs $G$ of order $n$ and diameter $d$
that admit a Laplacian eigenvalue $\lambda$
with
\[
m_G(\lambda)=n-d-k\ge2,
\]
where $m_G(\lambda)$ denotes its multiplicity
in $L(G)$.
\end{problem}

\section*{Declaration of competing interest}
The authors declare that they have no known competing financial interests or personal relationships that could have appeared to influence the work reported in this paper.

\section*{Data availability}
The proofs and explicit constructions supporting
the theoretical results are contained in the article.



\end{document}